\documentclass[11pt,a4paper,reqno]{amsart}
\usepackage[T1]{fontenc}
\usepackage{lmodern}
\usepackage{microtype}
\usepackage{amsmath,amssymb,amsthm,mathtools}
\usepackage[a4paper,margin=25mm,headsep=6mm]{geometry}
\usepackage[colorlinks=true,linkcolor=blue,citecolor=blue,urlcolor=blue]{hyperref}
\hypersetup{pdftitle={A proof of Thomasse's conjecture on long directed paths},pdfauthor={Yangyang Cheng and Frederic Folz}}
\newtheorem{theorem}{Theorem}[section]
\newtheorem{lemma}{Lemma}[section]
\newtheorem{claim}{Claim}[section]
\newtheorem{conjecture}{Conjecture}[section]
\newtheorem{observation}{Observation}[section]
\theoremstyle{definition}
\newtheorem*{definition}{Definition}
\DeclareMathOperator{\start}{start}
\DeclareMathOperator{\en}{end}
\newcommand{\Nplus}{N_G^+}
\newcommand{\D}{\mathcal D}
\newcommand{\Fk}{\mathcal F_{k,t}}
\allowdisplaybreaks[2]
\title[A proof of Thomass\'e's conjecture on long directed paths]{A proof of Thomass\'e's conjecture on long directed paths}
\author{Yangyang Cheng}
\address{Fakult\"at f\"ur Informatik und Mathematik, Universit\"at Passau, Innstra\ss e 41, 94032 Passau, Germany}
\email{yangyang.cheng@uni-passau.de}
\thanks{Yangyang Cheng is partially supported by the Deutsche Forschungsgemeinschaft (DFG, German Research Foundation), project 542321564.}
\author{Frederic Folz}
\address{Altifina Discovery Lab, 66802 \"Uberherrn, Germany}
\email{research@altifina.com}

\begin{document}
\begin{abstract}
Let $d\geq 0$ be an integer. An oriented graph is a digraph with no $2$-cycles. We prove that every nonempty oriented graph of minimum outdegree at least $d$ contains a directed path of length $2d+1$, unless it is a disjoint union of regular tournaments of order $2d+1$. This settles a conjecture due to Stefan Thomass\'e in a strong form. This proof is obtained by using AI.

\end{abstract}
\maketitle

\section{Introduction}
An \emph{oriented graph} is a digraph with no $2$-cycles. Let $V(G)$ and $A(G)$ be the vertex and arc sets of an oriented graph $G$, and define $\Nplus(v):=\{u:vu\in A(G)\}$, $d_G^+(v):=|\Nplus(v)|$, and $\delta^+(G):=\min_{v\in V(G)}d_G^+(v)$. Throughout the paper, we use \emph{path} and \emph{cycle} as abbreviations for directed path and directed cycle. For $X\subseteq V(G)$, let $G-X:=G[V(G)\setminus X]$. The \emph{order} of a path or cycle is its number of vertices, and its length is its number of arcs. We write $|P|$ and $|C|$ for the orders of a path $P$ and a cycle $C$, respectively; thus a path $P$ has length $|P|-1$. A path may be a singleton. Write $\start(P)$ and $\en(P)$ for its two endpoints, and $P+H$ for the concatenation of disjoint paths when $\en(P)\to\start(H)$. A path $P$ \emph{enters} $v$ if $\en(P)\to v$. A tournament of order $2d+1$ is \emph{regular} if every vertex has outdegree $d$.

For any finite nonempty digraph, it is easy to obtain a path of length at least the minimum outdegree $d$. Thomass\'e asked whether every oriented graph of minimum outdegree $d$ admits a path of length $2d$, as recorded in the problems from the 2005 Oberwolfach meeting \cite{mohar}. The conjecture is also included among the unsolved problems in Bondy and Murty's standard textbook \emph{Graph Theory}. Thomass\'e conjectured a stronger bound $d(g-1)$ for digraphs of directed girth $g$. However, this stronger version was shown to be false for every $g\geq 4$ by Cheng and Keevash \cite{cheng}. In this paper, we prove the $2d$ bound for oriented graphs corresponding to the remaining case $g\geq 3$.

Note that regular tournaments of order $2d+1$ show that the bound $2d$ cannot be increased in general. Previous lower bounds include $3d/2$ by \cite{cheng} and, recently, $2d-o(d)$ by \cite{ren}. We prove the conjectured bound in the following form.

\begin{theorem}\label{thm:bound}
Let $d\geq 0$ be an integer. Every oriented graph $G$ with $\delta^+(G)\geq d$ contains a path of length at least $2d$.
\end{theorem}

We will also prove the following strengthening:

\begin{theorem}\label{thm:strong}
Let $d\geq 0$ be an integer and let $G$ be an oriented graph with $\delta^+(G)\geq d$. Then either $G$ contains a path of length $2d+1$, or $G$ is a disjoint union of regular tournaments of order $2d+1$. In the latter case its maximum path length is $2d$.
\end{theorem}

\begin{proof}[Proof of Theorem~\ref{thm:bound}]
Let $d\geq 0$ be an integer and let $G$ be any nonempty oriented graph with $\delta^+(G)\geq d$. Apply Theorem~\ref{thm:strong}. If $G$ has a path of length $2d+1$, we are done. Otherwise, $G$ is a nonempty disjoint union of regular tournaments of order $2d+1$; Observation~\ref{obs:ham} gives a Hamilton path of length $2d$ in any component.
\end{proof}

We will prove the stronger Theorem~\ref{thm:strong} by assuming the minimum counterexample. The proof is based on a key Lemma (Lemma \ref{lem:sep}). The proof of Lemma \ref{lem:sep} used a variant of P\'osa's rotation technique for the $1$-path-cycle (introduced in Section 2) as well as some structural analysis. This idea is not new, for example, Lo and Patel in \cite{LoPatel} already used the similar ideas to prove the existence of Hamilton cycles in obustly expanding digraphs.

\section{Preliminaries and the minimum counterexample}
Let $G$ be any oriented graph and $S$ be its vertex set. The induced graph $G[S]$ is a subgraph of $G$ with vertex set $S$ and arc set $\{uv\in A(G)\mid u,v\in S\}$. A subgraph $H$ of $G$ is a component if $H$ is induced and there is no arc between $V(H)$ and $V(G)\setminus V(H)$.

\begin{observation}\label{obs:ham}
Suppose that $H$ is a regular tournament of order $2d+1$, where $d\geq 0$. Then every vertex in $H$ is the initial vertex of a Hamilton path and the terminal vertex of a Hamilton path. If $H$ is an induced subgraph of an oriented graph $G$ with no path of order $2d+2$, then $H$ is a component.
\end{observation}
\begin{proof}
Fix $v\in V(H)$ and choose a longest path $P=p_1,\ldots,p_m$ in $H$ starting at $v$ (hence $p_1=v$). Suppose that $V(H)\setminus V(P)$ is not empty. If $u\in V(H)\setminus V(P)$ has an in-neighbour on $P$, let $p_i$ be its last in-neighbour on $P$. If $i=m$, append $u$; otherwise $u\to p_{i+1}$, so insert $u$ after $p_i$. In either case we obtain a longer path starting at $v$, a contradiction. Thus no arc of $H$ leaves $V(P)$. Hence $|V(P)|\geq d+1$ and $|V(H)\setminus V(P)|\geq d+1$, but this implies that $|V(H)|\geq 2d+2$, a contradiction. Therefore, we get $V(P)=V(H)$ and this finishes the proof of the first part.

For the second part, note only that the existence of any arc between $H$ and $G-H$ will result in a directed path of order at least $2d+2$, which is a contradiction.
\end{proof}

We will prove Theorem~\ref{thm:strong} by contradiction. Suppose that $G$ is the minimum counterexample to Theorem~\ref{thm:strong}. It follows that $G$ has only one component and $|G|\geq 2d+2$. We show that $G$ is strongly connected. If not, consider the decomposition of $G$ into strongly connected components and let $H$ be a terminal component in the decomposition. It follows that $\delta^+(H)\geq d$. By assumption, Theorem~\ref{thm:strong} is true for $H$. If $H$ contains a path of length $2d+1$, then $G$ contains a path of length $2d+1$, a contradiction. Therefore, $H$ is a disjoint union of regular tournaments of order $2d+1$. By strong connectivity, $H$ is a regular tournament of order $2d+1$. Since $G$ has only one component, there exists at least one arc between $H$ and $G-H$. This violates Observation~\ref{obs:ham}.

Therefore, throughout the paper, we will assume that $G$ is finite and strongly connected, $\delta^+(G)\geq d$, and $|V(G)|\geq 2d+2$, while $G$ has no path of order $2d+2$. Moreover, for every nonempty proper subset $X\subsetneq V(G)$ and every integer $c\geq 0$ with $\delta^+(G[X])\geq c$, the pair $(G[X],c)$ satisfies Theorem~\ref{thm:strong}; otherwise it would be a smaller finite counterexample pair. This conclusion applies whether or not $G[X]$ is strongly connected.

A $1$-path-cycle, or packing, is a pair $F=(P,\D)$, where $P$ is a nonempty path, $\D$ is a family of cycles, and the members of $\{P\}\cup\D$ are pairwise vertex-disjoint. Put
\[
 V(F):=V(P)\sqcup\bigsqcup_{C\in\D}V(C),\qquad |F|:=|V(F)|,
\]
and define
\begin{equation}\label{eq:NL}
\begin{aligned}
 N&:=\max\{|P|:P\text{ is a nonempty path in }G\},\\
 L&:=\max\{|F|:F\text{ is a packing in }G\}.
\end{aligned}
\end{equation}
Thus $L\geq N$. Our minimum counterexample assumptions give
\[
 N\leq 2d+1<|V(G)|.
\]
Suppose that $F$ is a packing of order $m$ with $\D\subseteq\mathcal C$. Then, by deleting vertices from the path or breaking some vertices from the cycles, it follows that for any $m_1\leq m$, $F$ contains a packing $F_1$ of order $m_1$ using cycles from $\mathcal C$. We will select a packing $F^*=(P^*,\D^*)$ according to the following rules: If $L=N$, choose a longest path $P^*$ and a vertex $z\notin V(P^*)$, and set
\[
 k=t=1,\qquad K=\{z\}.
\]
If $L>N$, among all packings $F=(P,\D)$ of order $N+1$, first maximize $k$ and then minimize $t$, where
\begin{equation}\label{eq:kt}
 k:=\min_{C\in\D}|C|,\qquad t:=|\{C\in\D:|C|=k\}|.
\end{equation}
Such packings exist by the preceding discussion, and each has a cycle since its order exceeds $N$ (in the first case, we allow a single vertex as a trivial cycle). We fix a cycle $K\in\D^*$ of order $k$.

\begin{definition}[$(k,t)$-admissible packings]
For any fixed positive integers $k,t$ and any induced subgraph $H$ of $G$, a family $\D$ of pairwise vertex-disjoint cycles in $H$ is $(k,t)$-admissible if
\begin{equation}\label{eq:adm}
 |C|\geq k\quad(C\in\D),\qquad |\{C\in\D:|C|=k\}|\leq t-1.
\end{equation}
A packing $F_1=(P,\D)$ in $H$ is $(k,t)$-admissible if its cycle family $\D$ is $(k,t)$-admissible. The empty cycle family is admissible. Denote the class of all such packings in $H$ by
\[
 \Fk(H):=\{(P,\D):(P,\D)\text{ is a packing in }H\text{ satisfying }\eqref{eq:adm}\}.
\]
When $k,t$ are fixed, we abbreviate $(k,t)$-admissible to admissible.
\end{definition}

We will use the following two facts:
\begin{equation}\label{eq:bound}
 |F_1|\leq N\qquad(\forall F_1\in\Fk(G)),
\end{equation}
and
\begin{equation}\label{eq:outsideK}
 \exists F_0\in\Fk(G-V(K))\qquad\text{such that}\qquad |F_0|=N+1-k.
\end{equation}
Indeed, if $L=N$, \eqref{eq:bound} follows from the definition of $L$, and $P^*$ gives the required packing outside $K$. Suppose $L>N$. By our choice of $F^*$, we get $|F^*|=N+1$ and $\D^*$ includes $K$, where $|K|=k$. Hence $F_0=(P^*,\D^*\setminus\{K\})$ satisfies \eqref{eq:outsideK}. For \eqref{eq:bound}, suppose otherwise and let $F_1=(P_1,\D_1)\in\Fk(G)$ be such that $|F_1|>N$. We delete some vertices from $P_1$ and break the largest cycles from $\D_1$ one by one to obtain a new packing $F_2=(P_2,\D_2)$ of order $N+1$. Obviously, $\D_2$ is not empty; otherwise $G$ will have a path of order at least $N+1$, a contradiction. Besides, $\D_2$ contains at least one cycle of length at least $k$ and at most $t-1$ cycles of length $k$. If each cycle in $\D_2$ has length more than $k$, this contradicts our choice of $F^*$ since $k$ is maximized. If $\D_2$ contains at least one, at most $t-1$ cycle of length $k$, this again contradicts our choice of $F^*$ since $t$ is minimized.

Throughout the paper, the parameters $N,L,K,k,t$ are fixed unless explicitly stated otherwise. We identify $K$ with its vertex set $V(K)$.

\section{A Useful lemma}
Choose an arbitrary set $A\subseteq V(G)$ such that $K\subseteq A$ and $G[A]$ is strongly connected. Let $N_1>N-k$ be an integer for which a packing of order $N_1$ from $\Fk(G)$ exists in $G-A$. For example, when $A=K$, we can choose $N_1=N-k+1$. Among these packings, choose $(Y,\D_S)$ so that its set of cycle vertices
\[
 S:=\bigsqcup_{C\in\D_S}V(C)
\]
is maximal under inclusion, and put
\[
 M(S,Y):=V(Y)\cup\bigl(\Nplus(\en(Y))\cap S\bigr).
\]
The auxiliary choices $A,N_1,(Y,\D_S)$ may be made anew in each application; the parameters $G,d,N,K,k,t$ remain fixed.

\begin{lemma}\label{lem:sep}
Suppose that $N_1,A,S,Y$ are as above and there is a path $T$ in $G$ with $|T|\geq k$, $V(T)\cap(S\cup V(Y))=\varnothing$, and either (i) $V(T)\subseteq A$ or (ii) no admissible packing in $G-A$ has order greater than $N_1$. Then
\begin{equation}\label{eq:sep}
 \Nplus(\en(T))\cap M(S,Y)=\varnothing.
\end{equation}
\end{lemma}
\begin{proof}
First, by the strong connectivity of $G[A]$, every vertex $a\in A$ is the initial vertex of a $k$-vertex path $P_a$ in $G[A]$. Suppose $\en(T)\to s$ for some $s\in M(S,Y)$. If $s\in S$, let $C_s\in\D_S$ be the cycle containing $s$, let $e_1$ be the in-arc of $s$ in $C_s$, and let $P'=C_s-e_1$. If $s\in V(Y)$, then take $P'=Y[s,\en(Y)]$. Let $F'=(P',\D')$ be the packing with path $P'$ and cycle family $\D'$, where $\D'=\D_S\setminus\{C_s\}$ if $s\in S$ and $\D'=\D_S$ if $s\in V(Y)$. Let $X$ be the vertex set of $F'$; hence $S\subseteq X$. Besides, we have $|X|+|T|\leq N$ by \eqref{eq:bound}, and hence $|X|\leq N-k<N_1$ by $|T|\geq k$.

Let $Y_1=Y-X$. Thus $X,V(Y_1)$, and $V(T)$ are pairwise disjoint, $(X\cup V(Y_1))\cap A=\varnothing$, and
\begin{equation}\label{eq:invariants}
 \start(P')=s,\qquad \en(Y_1)\to s,\qquad |X|+|Y_1|=N_1.
\end{equation}
Keep $s$ and $T$ fixed. For any packing $(P,\D)$ with $P=p_1,\ldots,p_\ell$, where $p_1=s$, $p_\ell=v$, we introduce the following two rotations.

\smallskip\noindent\textbf{Open a cycle.} If $v\to h$ with $h\in V(C)$ and $C\in\D$, let $e_h$ be the in-arc of $h$ in $C$ and let $C_h=C-e_h$ be the path starting at $h$, and replace
\[
 (P,\D)\longmapsto(P+C_h,\D\setminus\{C\}).
\]
The new end of $P+C_h$ is the predecessor of $h$ on $C$.

\smallskip\noindent\textbf{Close a long suffix.} If $v\to p_i$, where $2\leq i\leq\ell-2$, and the cycle $C=(p_i,\ldots,p_\ell,p_i)$ has order greater than $k$, replace
\[
 (P,\D)\longmapsto((p_1,\ldots,p_{i-1}),\D\cup\{C\}).
\]
The new end is $p_{i-1}$. Note that both rotations preserve $X$, the initial vertex $s$, and \eqref{eq:adm} if we start the rotation from $F'$. Hence the packing is always in $\Fk(G)$. We call such a packing rotated, and $P$ is a rotated path if it is obtained by a finite sequence of rotations performed on $F'$.

Whenever rotations yield an end $v$ with $v\to h$ and
\[
 h\notin A\cup X\cup V(Y)\cup V(T),
\]
we append $h$ to the path in the packing. Prepending $T$ to this enlarged path gives $|X|+1+|T|\leq N$ by \eqref{eq:bound}, and hence
\[
 N_1-(|X|+1)>N-k-(|X|+1)\geq N-|T|-(|X|+1)\geq 0.
\]
This implies $|Y_1|\geq 2$, since otherwise we get $N_1\leq|X|+1$, a contradiction. We may therefore delete the first vertex of $Y_1$: the remaining path is nonempty and still enters $s$. This preserves \eqref{eq:invariants}, all disjointness conditions, and $|X|+|T|\leq N$. Repeat until no extension of this kind is possible from any packing obtainable by rotations. The process terminates because $|X|$ increases at every extension and $G$ is finite.

Fix the resulting packing and $Y_1$. Relative to this fixed packing, let $R\subseteq X$ be the set of all ends obtainable by finite sequences of the permitted rotations, including the empty sequence.

We have $R\neq\varnothing$ and
\begin{equation}\label{eq:termination}
 \Nplus(v)\subseteq A\cup X\cup V(Y)\cup V(T)
\end{equation}
for any $v\in R$. Put $z:=N-k-|X|\geq 0$.

\begin{claim}\label{cl:targets}
\textup{(i)} For every $v\in R$, $\Nplus(v)\subseteq X\cup V(Y_1)$. \textup{(ii)} If $v\to h$ with $h\in V(Y_1)$, and $H=Y_1[h,\en(Y_1)]$, then
\begin{equation}\label{eq:suffix}
 |H|\leq N-|T|-|X|\leq z.
\end{equation}
\textup{(iii)} For every rotated path $P$ ending at $v$, one has $|P|+|H|\leq k$.
\end{claim}
\begin{proof}
Fix a rotated packing $(P,\D)$ with $P$ ending at $v$. An arc $v\to a$ with $a\in A$ would give the packing $(Y_1+P+P_a,\D)$ of order $N_1+k>N$, where $P_a$ is a $k$-vertex path in $G[A]$ starting at $a$. This contradicts \eqref{eq:bound}. An arc $v\to a$ with $a\in V(T)\setminus A$ would give the packing $(Y_1+P+(a),\D)$ outside $A$ of order $N_1+1$. By condition (ii) of the Lemma, this is not possible. Hence $\Nplus(v)\subseteq X\cup V(Y_1)$.

For $h\in\Nplus(v)\cap V(Y_1)$, the packing $(T+P+H,\D)$ gives \eqref{eq:suffix} by \eqref{eq:bound}. Let $C_1$ be the cycle $P+H+\en(H)s$. If $|C_1|=|P|+|H|>k$, this cycle together with $\D$ would still satisfy \eqref{eq:adm} and would partition $S'=X\cup V(H)$, with
\[
 S\subsetneq S',\qquad N_1-|S'|\geq N_1-(N-k)>0.
\]
The latter inequality comes from $|S'|+|T|\leq N$ by \eqref{eq:bound}. Using the unused prefix of $Y$ as the path would give a packing of order $N_1$ in $G-A$ whose cycle vertex set contains $S$ as a proper subset, contrary to its choice. Thus $|C_1|=|P|+|H|\leq k$.
\end{proof}

\begin{claim}\label{cl:Q}
There is a set $Q\subseteq X$ with
\begin{equation}\label{eq:Q}
 |Q|=|R|,\qquad s\in Q.
\end{equation}
For every rotated path $P$ ending at $v$, we have $D_v:=\Nplus(v)\setminus Q\subseteq V(Y_1)\cup V(P)$. For each $u\in D_v$, let $C_u=(Y_1+P)[u,v]+vu$ be the cycle closed by $vu$ on $Y_1+P$. Then $3\leq |C_u|\leq k$.
\end{claim}
\begin{proof}
Given any rotated packing $F=(P,\D)$ with $P$ ending at $v$, define a permutation $\sigma_F$ of $X$ by following the direction of the cycles and the path. Let $P=p_1,\ldots,p_\ell$ ($p_1=s$, $p_\ell=v$). We define
\[
 \sigma_F(p_i)=p_{i+1}\quad(1\leq i<\ell),\qquad \sigma_F(v)=s.
\]
Similarly, for any cycle $C=u_1\cdots u_t\in\D$, we define $\sigma_F(u_i)=u_{i+1}$ for $1\leq i<t$ and $\sigma_F(u_t)=u_1$. Set $Q=\sigma_F(R)$. A rotation replaces the old end $v$ by the predecessor $u$ of its target. In either kind of rotation, the images of $u$ and $v$ are exchanged and all other images remain unchanged. Hence $\sigma_{F_1}(R)=\sigma_{F_2}(R)$ for any rotated packings $F_1$ and $F_2$, which implies that $Q$ is independent of the rotation. It follows that $|Q|=|R|$ by definition.

If $v\to h$ with $h$ on some cycle $C\in\D$, let $wh\in A(C)$ be the in-arc of $h$ in $C$. The rotation gives a new path $P_1=P+(C-wh)$, which implies that $w\in R$ and hence $h=\sigma_F(w)\in Q$. Therefore, we get $D_v\subseteq V(Y_1)\cup V(P)$ by (i) of Claim~\ref{cl:targets}. Now let $C_u$ be the cycle closed by $vu$ on $Y_1+P$, where $u\in D_v$. Suppose that $|C_u|>k$. If $u\in V(P)$, a rotation of $P$ at $u$ will give $w\in R$, where $wu\in A(P)$, and hence $\sigma_F(w)=u\in Q$, a contradiction. Hence $u\in V(Y_1)$, but if so, the new packing $F_1=(P_1,\D_1)$ with $P_1=Y_1[\start(Y_1),u^-]$ ($u^-$ is the prefix of $u$ on $Y$) and $\D_1=\D\cup\{C_u\}$ is a packing of order $N_1$ and $\bigcup_{C\in\D_1}V(C)$ properly contains $S$ as a subset, which contradicts our assumption. Therefore, $3\leq|C_u|\leq k$ and this finishes the proof of the claim.
\end{proof}

Write
\[
 r:=|R|=|Q|,\qquad j:=|R\cap Q|,\qquad w:=|X\setminus(R\cup Q)|.
\]
Then $|X|=2r-j+w$ and
\begin{equation}\label{eq:identity}
 2r-j+w+k+z=N.
\end{equation}

\begin{claim}\label{cl:count}
For every $v\in R$,
\begin{equation}\label{eq:targetcount}
 2|D_v|\leq k-1+w+z.
\end{equation}
\end{claim}
\begin{proof}
The bound is immediate if $D_v=\varnothing$. Otherwise choose a rotated packing $F=(P,\D)$ with $P$ ending at $v$ and write $Y_1+P=l_1\cdots l_m$, where $m=|Y_1|+|P|$. By Claim~\ref{cl:Q},
\[
 l_i\in D_v\quad\Longrightarrow\quad 3\leq m-i+1\leq k.
\]
For $D_v^+:=\{l_{i+1}:l_i\in D_v\}$, we have $|D_v^+|=|D_v|$, and
\[
 D_v\cup D_v^+\subseteq\{l_i:\max\{1,m-k+1\}\leq i\leq m-1\}.
\]
The set on the right has at most $k-1$ vertices. Hence
\begin{equation}\label{eq:overlap}
 2|D_v|\leq k-1+|D_v\cap D_v^+|.
\end{equation}
Note that each vertex in $D_v\cap D_v^+$ corresponds to an adjacent pair $l_i,l_{i+1}\in D_v$. By Claim~\ref{cl:Q}, we get $l_i\in V(P)\cup V(Y_1)$. If $l_i\in X$, then by definition, $\sigma_F(l_i)=l_{i+1}\notin Q$, so $l_i\notin R\cup Q$; there are at most $w$ such $l_i$. If $l_i\in V(Y_1)$, then by \eqref{eq:suffix}, $|Y_1[l_i,\en(Y_1)]|\leq z$. Thus $|D_v\cap D_v^+|\leq w+z$ and this finishes the proof of the claim.
\end{proof}

Suppose that $v\in R$. By $\delta^+(G)\geq d$ and \eqref{eq:targetcount}, we get
\begin{equation}\label{eq:degree}
 2d\leq 2|\Nplus(v)\cap Q|+2|D_v|\leq 2|\Nplus(v)\cap Q|+k-1+w+z.
\end{equation}
We will prove the lemma by showing that $N>2d+1$, which is a contradiction.

\smallskip\noindent\textbf{Case 1:} If $j>0$, an averaging argument in $G[R\cap Q]$ gives a vertex $v\in R\cap Q$ with
\[
 |\Nplus(v)\cap Q|\leq r-j+\frac{j-1}{2}.
\]
Together with \eqref{eq:identity} and \eqref{eq:degree}, this gives $2d\leq N-2\leq 2d-1$, a contradiction.

\smallskip\noindent\textbf{Case 2:} If $j=0$, let $F=(P,\D)$ be a rotated packing with $P$ ending at $v$. Since $s\in Q$, $v\in R$, and $Q\cap R=\varnothing$, we get $s\neq v$. Let $u$ be the in-neighbour of $v$ on $P$. Now $\sigma_F(u)=v\notin Q$ implies $u\notin R$, and $u\to v$ implies $u\notin\Nplus(v)$ because $G$ is oriented. If $u\in Q$, then $|\Nplus(v)\cap Q|\leq r-1$, so
\[
 2d\leq 2(r-1)+k-1+w+z=N-3.
\]
Otherwise $u\in X\setminus(R\cup Q)$. Since $u\notin D_v$, this vertex cannot be the first vertex of an adjacent pair of neighbours in $D_v$. Hence the upper bound on $|D_v\cap D_v^+|$ can be improved to
\[
 |D_v\cap D_v^+|\leq w-1+z.
\]
This implies $2|D_v|\leq k-2+w+z$ by \eqref{eq:overlap}. This inequality also holds when $D_v=\varnothing$, since $w\geq 1$ and $k\geq 1$. Hence
\[
 2d\leq 2r+k-2+w+z=N-2.
\]
Both cases contradict $N\leq 2d+1$, and this finishes the proof of the lemma.
\end{proof}

\section{Proof of Theorem~\ref{thm:strong}}
\begin{lemma}\label{lem:regions}
Let $G$ be the minimum counterexample to Theorem~\ref{thm:strong}, and let the parameters $N,L$ and the cycle $K$ be defined in Section 2. There are pairwise disjoint sets $E,U,V\subseteq V(G)$ and $M\subseteq E$, where $M=(\bigcup_{u\in U}\Nplus(u))\setminus U$. Put
\[
 x:=N-|E|,\qquad a:=d-|M|,\qquad b:=d-|E\setminus M|,
\]
and $W:=V(G)\setminus(U\cup E)$. These sets satisfy the following properties:
\begin{itemize}
\item $U,V\neq\varnothing$; $E$ has an admissible cycle partition; $G[U]$ is strongly connected, $x\geq k$, $0\leq a\leq b$.
\item Every path outside $E$ has bounded order:
\begin{equation}\label{eq:pathbound}
 |P|\leq x\qquad\text{for every path }P\subseteq G-E.
\end{equation}
\item The minimum outdegree of $G[U]$ satisfies
\begin{equation}\label{eq:a}
 \delta^+(G[U])\geq a,\qquad 2a+1\leq x.
\end{equation}
\item The external neighbourhoods of vertices in $V$ satisfy
\begin{equation}\label{eq:externalV}
 \Nplus(v)\setminus V\subseteq E\setminus M\qquad(v\in V).
\end{equation}
\item The minimum outdegree of $G[V]$ satisfies
\begin{equation}\label{eq:b}
 \delta^+(G[V])\geq b,\qquad 2b+1\leq x.
\end{equation}
\end{itemize}
\end{lemma}
\begin{proof}
By \eqref{eq:bound}, every admissible packing in this proof has order at most $N$. We will use Lemma~\ref{lem:sep} several times with different parameters.

Among admissible packings disjoint from $K$, choose $(Y,\D_S)$ first with maximum order $N_1$ and then with maximum $|S|$, where $S:=\bigsqcup_{C\in\D_S}V(C)$. Let $n:=|S|$ and $y:=\en(Y)$. By \eqref{eq:outsideK}, $N_1\geq N+1-k>N-k$. Let $U$ be the set reachable from $K$ in $G-S$.

\begin{claim}\label{cl:first}
One has
\begin{equation}\label{eq:separation1}
 M\subseteq S,\qquad U\cap V(Y)=\varnothing,\qquad \Nplus(y)\cap M=\varnothing,
\end{equation}
and
\begin{equation}\label{eq:lowera}
 \delta^+(G[U])\geq a\geq 2d+1-n-k\geq N-n-k\geq 0.
\end{equation}
The graph $G[U]$ is strongly connected. Every $u\in U$ is the initial vertex of a $k$-vertex path in $G[U]$ and the terminal vertex of a $k$-vertex path in $G[U]$.
\end{claim}
\begin{proof}
The definition of $U$ gives $M\subseteq S$. Suppose that either $U\cap V(Y)\neq\varnothing$ or $\Nplus(y)\cap M\neq\varnothing$. Then we can find a path $T$ outside $V(Y)\cup S$ with $|T|\geq k$ and $\Nplus(\en(T))\cap V(Y)\neq\varnothing$ or $\Nplus(\en(T))\cap\Nplus(y)\neq\varnothing$. Applying Lemma~\ref{lem:sep} with $A=K$, by condition (ii) and our assumption that $N_1$ is maximum, we get a contradiction. Hence \eqref{eq:separation1} holds.

An out-neighbour of $y$ outside $S\cup V(Y)\cup K$ would extend the packing outside $K$, which contradicts our assumption that $N_1$ is maximum. An arc from $y$ to $K$ would extend the packing to a larger admissible packing of order $N_1+k>N$, which contradicts \eqref{eq:bound}. Hence $\Nplus(y)\subseteq S\cup V(Y)$. Also $|\Nplus(y)\cap V(Y)|\leq k-1$. Suppose not, and let $y'$ be the first vertex on $Y$ that belongs to $\Nplus(y)$. If $y'=\start(Y)$, then $(P,\D_S\cup\{Y+yy'\})$ is an admissible packing of order at least $N_1+k>N$, a contradiction. Here $P$ is any path inside $K$ of order at least $k$. Hence we assume $y'\neq\start(Y)$. Let $y''y'\in A(Y)$, and hence $(Y[\start(Y),y''],\D_S\cup\{Y+yy'\})$ is an admissible packing outside $K$, while $\D_S\cup\{Y[y',y]+yy'\}$ has larger order than $\D_S$, which contradicts our assumption. Therefore, we get $|\Nplus(y)\cap V(Y)|\leq k-1$, and by \eqref{eq:separation1}, we get
\[
 d\leq d_G^+(y)\leq n-|M|+k-1,\qquad \delta^+(G[U])\geq d-|M|.
\]
These two inequalities prove \eqref{eq:lowera}.

If $G[U]$ is not strongly connected, then it has a sink strongly connected component $H$ disjoint from $K$, with $\delta^+(H)\geq a$ by \eqref{eq:lowera}. Choose a shortest path $Q$ in $G[U]$ from $K$ to $H$. It meets $K$ only at its initial vertex and $H$ only at its terminal vertex. Prepend a path in $K$ ending at the initial vertex of $Q$, and extend the path inside $H$ until it cannot be extended further. This will give us a path of order at least $k+a+1$. Together with the cycles of $S$, this gives an admissible packing of order at least $n+k+a+1\geq N+1$, a contradiction.

For $u\in U\setminus K$, a shortest path from $u$ to $K$ meets $K$ only at its terminal vertex. Hence we can add to it a path of order at least $k$ inside $K$. This will give us a path of order at least $k$ starting from $u$. We can similarly obtain a path of order at least $k$ ending at $u$.
\end{proof}

Set $N_2:=N-k+1$. Since
\[
 1\leq N_2-n\leq N_1-n=|Y|,
\]
among all admissible packings of order $N_2$ in $G-U$ whose cycle vertex set contains $S$, choose one with cycle vertex set $E$ maximal under inclusion, and let $\D_E$ be its cycle family.

Define $x,b$ as in the statement, and put $q:=x-k+1$. Let $W=V(G)\setminus(U\cup E)$. Select a path $P$ of order at least $k$ in $K$. Hence $(P,\D_E)$ is an admissible packing, which should have order at most $N$. By $|K|\geq k$, it follows that $x=N-|E|\geq k$ and $q\geq 1$. Now let $P_1$ be any path of order $x+1$ in $G-E$. Then $(P_1,\D_E)$ is an admissible packing of order $x+1+|E|=N+1$, contradicting \eqref{eq:bound}. This proves \eqref{eq:pathbound}.

\begin{claim}\label{cl:second}
If $y'$ is the terminal vertex of a $q$-vertex path in $G[W]$, then
\begin{equation}\label{eq:second}
 \Nplus(y')\subseteq W\cup(E\setminus M),\qquad d^+_{G[W]}(y')\geq b.
\end{equation}
\end{claim}
\begin{proof}
Let $Y'$ be such a path. Then $(Y',\D_E)$ has order $N_2$, is disjoint from $U$, and is admissible. If there exists some $m\in\Nplus(y')\cap M$, choose $u\in U$ with $u\to m$ and a $k$-vertex path $T$ in $G[U]$ ending at $u$. Then $m\in M(E,Y')$ and $T$ enters $m$, contrary to Lemma~\ref{lem:sep} with $(A,N_1)=(U,N_2)$ and (i). This is because the set $U$ contains $K$, and $G[U]$ is strongly connected by Claim~\ref{cl:first}, so the hypotheses on $A$ hold. Therefore, $\Nplus(y')\cap M=\varnothing$.

If $y'\to u$ for $u\in U$, append a $k$-vertex path in $G[U]$ starting at $u$. With the cycle family $\D_E$ unchanged, this gives a packing of order $|E|+q+k=N+1$, which contradicts \eqref{eq:bound}. Thus $y'$ has no out-neighbour in $U\cup M$, proving \eqref{eq:second}. The lower bound $d^+_{G[W]}(y')\geq b$ follows directly from \eqref{eq:second} and the definition of $b$.
\end{proof}

Both $U$ and $W$ are nonempty, so $U$ is proper. Since $a$ is a nonnegative integer, by the minimum counterexample assumption and the minimum outdegree condition \eqref{eq:lowera}, we get that $G[U]$ contains a path of order at least $2a+1$. Hence \eqref{eq:pathbound} gives $2a+1\leq x$. This proves \eqref{eq:a}. Since
\[
 a+b=2d-|E|\geq N-1-|E|=x-1,
\]
we obtain $b\geq x-1-a\geq a$. Together with \eqref{eq:lowera} and $S\subseteq E$, this gives
\[
 b\geq a\geq N-n-k\geq x-k=q-1\geq 0.
\]
If $q=1$, take $V=W$. If $q\geq 2$, extend a $q$-vertex path maximally in $G[W]$ and we get a path $P'$. Its end is still the terminal vertex of a $q$-vertex path, so Claim~\ref{cl:second} gives at least $b$ out-neighbours in $W$, all on the extended path. As $b\geq q-1\geq 1$, the earliest out-neighbour of $\en(P')$ on $P'$ closes a cycle $C_W$ of order at least $b+1\geq q$. Let $V$ be the set reachable from $C_W$ in $G[W]$.

For $v\in V(C_W)$, we can delete the out-arc of $v$ on $C_W$ and hence we get a path $P''$ ending at $v$. For $v\in V\setminus V(C_W)$, choose a shortest path in $G[W]$ from $V(C_W)$ to $v$; it meets $C_W$ only at its initial vertex. Prepend a path of order $|C_W|$ inside $C_W$ and we get a path $P''$ ending at $v$. In either case the resulting path $P''$ has at least $q$ vertices; take its last $q$ vertices and we get a path $P'''$ of order $q$ ending at $v$.

In both cases $V\neq\varnothing$, every $v\in V$ is the terminal vertex of a $q$-vertex path in $G[W]$, and $\Nplus(v)\cap W\subseteq V$ by the definition of $V$. Claim~\ref{cl:second} now gives \eqref{eq:externalV} and $\delta^+(G[V])\geq b$. Since $V$ is disjoint from the nonempty set $U$, it is proper. As $b$ is a nonnegative integer, by the minimum counterexample assumption and \eqref{eq:pathbound} once more, we get $2b+1\leq x$, which proves \eqref{eq:b}.
\end{proof}

To finish the proof, we still need the following lemma:
\begin{lemma}\label{lem:equality}
Let $E,U,V,M,a,b,x$ and the admissible cycle family $\D_E$ be defined in Lemma~\ref{lem:regions}. One has
\begin{equation}\label{eq:equality}
 a=b=\frac{x-1}{2},\qquad N=2d+1.
\end{equation}
The graph $G[U]$ is a regular tournament of order $x$, and $G[V]$ is a disjoint union of tournaments of order $x$. Moreover,
\begin{align}
 \Nplus(u)\setminus U&=M\qquad(u\in U),\label{eq:exactU}\\
 \Nplus(v)\setminus V&=E\setminus M\qquad(v\in V).\label{eq:exactV}
\end{align}
\end{lemma}
\begin{proof}
Lemma~\ref{lem:regions} gives
\[
 x-1\leq a+b\leq\frac{x-1}{2}+\frac{x-1}{2}=x-1.
\]
Thus $a=b=(x-1)/2$. In particular, $x$ is odd. Since $a+b=2d-|E|$ and $x=N-|E|$, also $N=2d+1$.

Both $U$ and $V$ are nonempty and proper subsets. Their induced subgraphs have minimum outdegree at least $a=(x-1)/2$ and no path of order $x+1=2a+2$, by \eqref{eq:pathbound}. The minimum counterexample assumption therefore implies that both $G[U]$ and $G[V]$ are disjoint unions of regular tournaments of order $x$. Since $G[U]$ is strongly connected, it consists of only one tournament and hence $|U|=x$. Each $u\in U$ has exactly $a$ out-neighbours in $U$, and all its out-neighbours outside $U$ lie in $M$. As $a+|M|=d$, the minimum outdegree condition then forces \eqref{eq:exactU}. Likewise, each $v\in V$ has exactly $b$ out-neighbours in $V$, and all its out-neighbours outside $V$ lie in $E\setminus M$. Since $b+|E\setminus M|=d$, we obtain \eqref{eq:exactV}.
\end{proof}

\begin{proof}[Proof of Theorem~\ref{thm:strong}]
We first show that no arc goes from $W$ to $U$. Suppose not, and let $wu$ be such an arc with $w\in W$ and $u\in U$. By appending a Hamilton path in $U$ starting at $u$, we get a path of order $x+1$ in $G-E$, contrary to \eqref{eq:pathbound}. Since $G$ is strongly connected and $U$ is nonempty and proper, there is an arc $v\to u_0$ with $v\in E$ and $u_0\in U$.

Let $C$ be the cycle in $\D_E$ containing $v$, and let $s$ be the successor of $v$ on $C$. Choose a Hamilton path $H$ of $G[U]$ starting at $u_0$, using Observation~\ref{obs:ham}, and fix $z_0\in V$.

If $s\in M$, then $\en(H)\to s$ by \eqref{eq:exactU}. Replace $v\to s$ on $C$ by the path from $v$ through $H$ to $s$. This gives a cycle $C'$ with
\[
 V(C')=V(C)\sqcup U,\qquad |C'|=|C|+x>x\geq k.
\]
Hence $((z_0),(\D_E\setminus\{C\})\cup\{C'\})$ is an admissible packing of order $|E|+|U|+1=|E|+x+1=N+1$, contrary to \eqref{eq:bound}.

If $s\notin M$, then $z_0\to s$ by \eqref{eq:exactV}. Let $P'=(z_0)+(C-vs)+H$, and hence $(P',\D_E\setminus\{C\})$ is an admissible packing of order $|E|+|U|+1=N+1$, contrary to \eqref{eq:bound}.
\end{proof}

\section*{Further Directions}
We propose the following revised version of Thomass\'e's conjecture.
\begin{conjecture}
Every oriented graph $G$ with $\delta^+(G)\geq d$ and girth $g\geq 3$ contains a path of length  $d\lceil g/2 \rceil$.
\end{conjecture}
This conjecture seems much harder than the theorem proved in this paper. The method used in this paper does not work directly for this conjecture.

\section*{AI declaration}
This paper is an outcome of research at Altifina Discovery Lab. Its framework coordinates AI agents in a shared research workspace under human guidance. The proof and its internal mathematical checks used OpenAI GPT-6. Earlier investigations of marked paths also involved Anthropic Claude Opus 5.5.

The original proof was obtained on 27 November 2026, and its formalization was verified in Lean 4 that day. The Lean formalization and the original manuscript of the proof was pushed to a GitHub repository on 5 December at \url{https://github.com/Altifina-Dev/thomasse-lean}.

We digest the AI generated proof and reorganize it into the current form. The idea is similar to the original lean proof, the main difference is that we changed the basic assumption for the packing $F$ in section 2 and change the whole proof framework according to this new assumption. All the details of the proof were checked by the authors.

\end{document}